\documentclass[11pt]{article}
\usepackage{graphicx}
\usepackage[margin=1in]{geometry}
\usepackage{hyperref}
\usepackage{cancel}

\usepackage{amsfonts,amsmath,amsthm,amssymb}

\newcommand{\N}{\mathbb{N}}
\newcommand{\eps}{\varepsilon}

\newtheorem{theorem}{Theorem}
\newtheorem{lemma}[theorem]{Lemma}
\newtheorem{observation}[theorem]{Observation}

\title{A simple and full proof of termination of Buchholz hydras}
\author{Gabriel Nivasch\thanks{\texttt{gabrieln@ariel.ac.il}. Computer Science Department, Ariel University, Ariel, Israel} \and Lior Shiboli\thanks{\texttt{lior12sh@gmail.com}. Computer Science Department, Ariel University, Ariel, Israel}}
\date{}

\begin{document}

\maketitle

\begin{abstract}
    Buchholz introduced in 1987 a generalization of the Kirby--Paris hydra mathematical game. He proved that in his hydra game, the battle will always terminate if Hercules always chops off the rightmost head. In 1988, Okada gave a short alternative proof of termination, which relies on the well-ordering of Takeuti's ordinal diagrams. Okada's argument applies to any sequence of head choices by Hercules, but it assumes a more restrictive replication rule than the one given by Buchholz.

    In this paper we present a simple, self-contained, ordinal-free proof of termination of the Buchholz hydra battle, for Buchholz's original rule and with no rightmost-head restriction. We also show that termination under Okada's rule implies termination under the Buchholz rule, so Okada's ordinal-diagram-based proof can be easily completed.
\end{abstract}

\section{Introduction}

Inspired by the mythological battle between Hercules and the Hydra, Kirby and Paris introduced in 1982 \cite{KP} a mathematical game in which a hydra is represented by a finite collection of rooted trees, whose leaves are its heads. Whenever Hercules chops off a head, the hydra may respond by replicating branches near the severed head. In 1987, Buchholz \cite{B} generalized this game by assigning labels to the nodes of the trees, allowing larger subtrees to be replicated and the hydra to grow in height as well as in width. Although a hydra can grow dramatically during a battle, the remarkable fact is that every battle nevertheless terminates, regardless of the choices made by Hercules or the hydra. Moreover, suitable formalizations of termination are unprovable in Peano Arithmetic for the Kirby--Paris game and in a much stronger logical system for Buchholz's game. Hydra games thus provide a natural link between proof theory and theoretical computer science, particularly in the study of program termination and term rewriting.

\subsection{Kirby--Paris hydras}

\begin{figure}
    \centering
    \includegraphics[width=13cm]{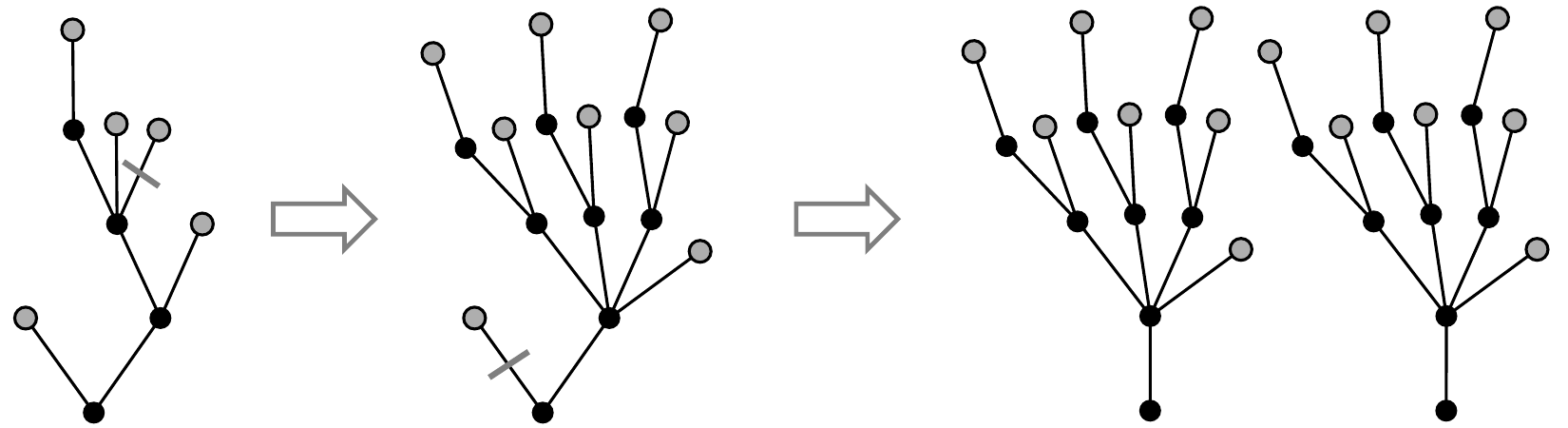}
    \caption{The Kirby--Paris hydra.}
    \label{fig_KP_hydra}
\end{figure}

The Kirby--Paris game is defined as follows (after minor modifications): A \emph{hydra} is a forest of rooted trees containing finitely many nodes in total. At each step $i$ of the battle, Hercules chooses a \emph{head} (leaf of a tree) $u$ of the hydra, and chops it off, removing $u$ and its incident edge. Then the hydra chooses a \emph{replication parameter} $n_i\in\N$ and sprouts new heads and branches, as follows: Let $v$ be the parent of $u$, and let $w$ be the parent of $v$ (if they exist). Then the hydra makes $n_i$ new copies of the subtree rooted at $v$ (after the deletion), all attached to $w$. If $v$ is a root then the new copies are separate trees. If $u$ itself is a root then that root simply disappears (and the parameter $n_i$ has no consequence). See Figure \ref{fig_KP_hydra}.

The main results of Kirby and Paris are:
\begin{theorem}[Kirby--Paris \cite{KP}]\label{thm_KP_terminates}
There exists no infinite hydra battle. In other words, for every initial hydra $H$, every infinite sequence $(n_i)_{i\in\N}$ of replication parameters, and every infinite sequence of head choices for Hercules, the resulting battle eventually reaches the empty hydra.
\end{theorem}

A particular case of Theorem \ref{thm_KP_terminates} occurs when the replication parameters are $n_i=i$ for all $i$. Since the parameter $n_i$ is bounded at each step, each hydra encountered during the course of the battle has a finite number of possible successors. In other words, the decision tree $T_H$ of the battle starting from $H$ has the property that every vertex of $T_H$ has finite degree. Hence, by K\H onig's lemma and Theorem \ref{thm_KP_terminates}, $T_H$ must be finite, and so there exists an upper bound $N=N(H)$ on the length of every battle starting from $H$. Nevertheless:

\begin{theorem}[Kirby--Paris \cite{KP}]\label{thm_KP_not_PA}
The first-order statement ``For every hydra $H$ there exists an upper bound $N$ on the length of every battle starting from $H$, when the replication parameters are $n_i=i$ for all $i$'' is not provable in Peano Arithmetic.
\end{theorem}

\begin{figure}
    \centering
    \includegraphics[width=13cm]{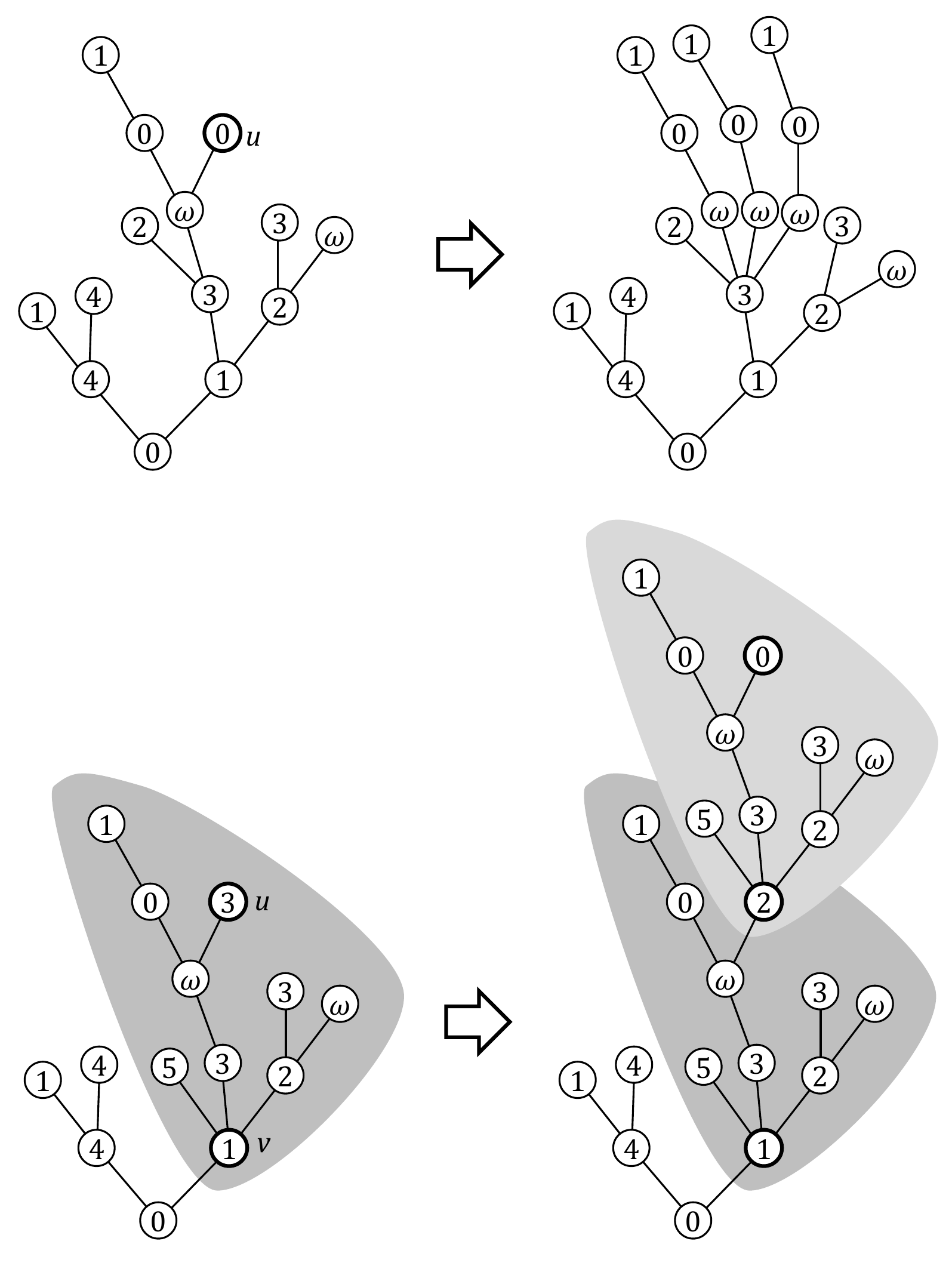}
    \caption{Replication rules for Buchholz's hydra.}
    \label{fig_Buchholz_rules}
\end{figure}

\subsection{Buchholz hydras}

Buchholz introduced in 1987 \cite{B} a more complex version of the hydra game. In Buchholz's game, every node $v$ of the hydra carries a label $l(v)\in\omega+1=\{0,1,2,\ldots\}\cup\{\omega\}$. The roots must be labeled $0$. As before, at each step Hercules chooses a head $u$ and chops it off. But now the branching behavior of the hydra depends on the label $l(u)$:
\begin{itemize}
    \item If $l(u)=0$ then we proceed as in the Kirby--Paris game: The node $u$ disappears along with its incident edge. The hydra chooses a replication parameter $n_i\in\N$, it makes $n_i$ new copies of the subhydra rooted at the parent $v$ of $u$ (after the deletion), all attached to the grandparent $w$ of $u$. If $w$ does not exist then the new copies are separate trees, and if $v$ does not exist then $u$ is a root, which just disappears. See Figure \ref{fig_Buchholz_rules} (top).
    
    \item Suppose $0<l(u)<\omega$. In this case, the node $u$ does not disappear; rather, its label decreases by $1$ but it sprouts branches on top of it. Specifically: Let $v$ be the closest ancestor of $u$ (on the path from $u$ to the root) that has label $l(v)<l(u)$. Such a node $v$ exists, since the root is labeled $0$. Let $T$ be the subtree rooted at $v$. Let $T'$ be obtained from $T$ by changing the label of $u$ to $0$ and changing the label of $v$ to $l(u)-1$. Then the new hydra is obtained by replacing $u$ by $T'$. See Figure \ref{fig_Buchholz_rules} (bottom). Here the replication parameter is of no consequence.

    \item If $l(u)=\omega$, then the hydra simply changes the label of $u$ to the replication parameter $n_i$ chosen by the hydra.
\end{itemize}

If the initial hydra has all labels smaller than $a$, then this property will be preserved throughout the battle. If all labels are $0$ then we get the Kirby--Paris hydras as a special case. The game is interesting enough without the label $\omega$. In fact, it is a quite challenging to prove termination even for the case where all the labels are in $\{0,1\}$.

After defining the game, Buchholz in \cite{B} focuses on the case in which Hercules always chops off the rightmost head. In this case, game decisions are made only by the hydra. Buchholz gives two proofs that there are no infinite battles when Hercules always chops off the rightmost head. The presentation is quite terse, but the first proof (Section 1 of \cite{B}) works by explicitly constructing the well-founded decision tree of the game. The second author's M.Sc.~thesis \cite{shiboli_msc} contains an elucidation of this construction, for the special case of labels in $\{0,1\}$.

Buchholz provides a second proof in Section 2 of \cite{B}, where he shows that, although this second proof can be carried out in $(\Pi^1_1\text{-}\mathrm{CA}) + \mathrm{BI}$ for every specific hydra, the statement that quantifies the result over all hydras is independent of this logical system.

Under the rightmost-head restriction, Hercules cannot, for example, make a cut in a component $A$, then make a cut in another component $B$ while $A$ survives, and then return to $A$ while $B$ survives.

\begin{figure}
    \centering
    \includegraphics[width=13cm]{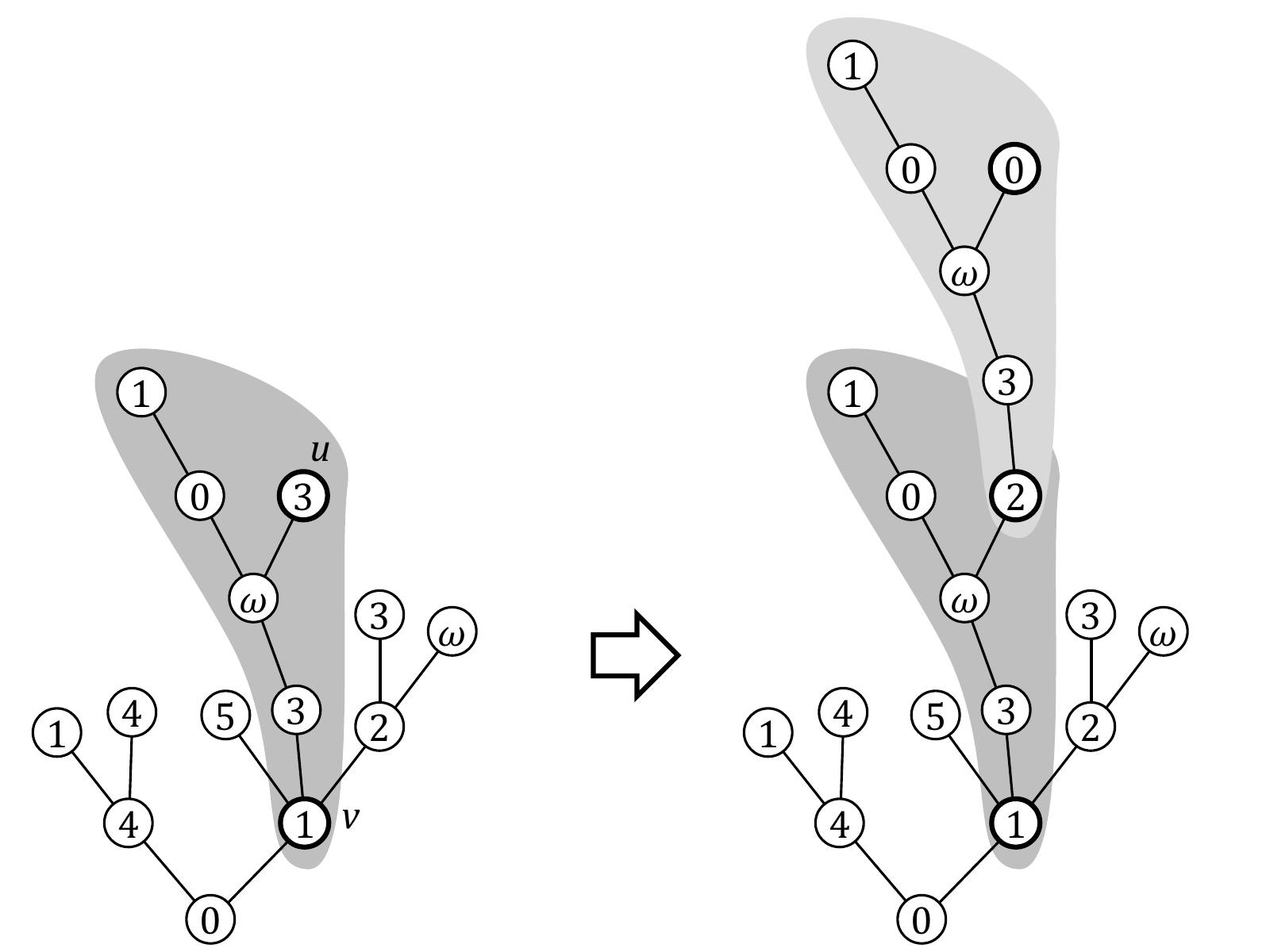}
    \caption{Okada's more restrictive replication rule}
    \label{fig_Okada_rule}
\end{figure}

Okada \cite{O} claimed a short alternative proof of termination, using the system $O(\omega+1,\{0\})$ of ordinal diagrams presented in Takeuti's \emph{Proof Theory} \cite[Sec.~26]{Takeuti1975} (see also \cite{kino}). Okada showed how to map hydras into this system so that each game move under his replication rule yields a smaller ordinal diagram. Thus, his proof relies on the well-ordering of $<_0$ on this system \cite{OkadaTakeuti1987}. Moreover, the $\#$ operation is invariant under permutations of its components (a property already explicit in \cite[Sec.~1, clause~6.4]{Takeuti1960}), so the representation ignores the ordering of sibling subtrees. Thus, Okada's proof applies to any sequence of head choices by Hercules, meaning it has no rightmost-head restriction. Unfortunately, Okada's proof assumes a more restrictive replication rule for the case $0<l(u)<\omega$: Okada assumes that, if $0<l(u)<\omega$, the children subtrees of $v$ that do not contain $u$ are not replicated (see Figure \ref{fig_Okada_rule}).\footnote{In \cite{O} page 252, Case 2, Okada lets the replicated subtree be $\nu=(i,\mu((0,0)/(i+1,0)))$, and not $(i,\delta_{m+1}\#\mu((0,0)/(i+1,0)))$. Here $\delta_{m+1}$ represents the other subtrees of the base node, which are not replicated. Furthermore, if $\delta_{m+1}$ were included in $\nu$, then the argument in Case 2 would fail. For example, consider the hydra represented by the ordinal diagram $\alpha=(0,(1,0)\#(1,0))$. Chopping off the rightmost head would yield, under Buchholz's original rule, the hydra whose ordinal diagram is $\beta=(0,(1,0)\#(0,((1,0)\#(0,0))))$. However, in the ordering of \cite[Definition~26.7]{Takeuti1975}, we have $\beta >_0 \alpha$.} This issue is hinted to by Okada and Takahashi \cite{OkadaTakahashi2019}, where they use generalized quasi-ordinal diagrams to prove termination of a variant of the Buchholz hydra game in which labels can come from an arbitrary well partial order, but in which the replication rules have a similar restriction (see Remark 3.6 in \cite{OkadaTakahashi2019}).

Another drawback of the ordinal-diagram approach is the inherent complexity of ordinal diagrams, since even the definition of the ordering itself is quite complex. 

Hydra games are also of interest in theoretical computer science, particularly in the study of termination of term rewriting systems. The connection between proof-theoretic methods and termination orderings in term rewriting has long been recognized \cite{DershowitzOkada1988}. Hydra games provide challenging examples of terminating systems whose simple rules give rise to highly complex computational behavior. Dershowitz and Moser \cite{DershowitzMoser2007} studied the Kirby--Paris hydra game both as a term rewriting system and as an arithmetic while program. More recently, Hirokawa and Middeldorp \cite{HirokawaMiddeldorp2025} provided a term rewriting encoding modulo associativity and commutativity that faithfully models arbitrary head choices by Hercules.

From a rewriting perspective, each legal hydra move constitutes a reduction step, and termination under arbitrary head choices and replication parameters corresponds to strong normalization. Endrullis, Klop, and Overbeek \cite[after Theorem 6.7]{EKO} conjectured strong normalization for their formulation of the Buchholz hydra rewrite relation. Furthermore, they showed \cite[Lemma 6.8]{EKO} that the iterative path ordering, which suffices to establish termination of Kirby--Paris hydras, cannot directly simulate the Buchholz hydra rewrite relation. Thus, Buchholz hydras provide a particularly interesting example for investigating the limitations of existing termination techniques. Fleischer \cite{Fleischer2009} writes that a simple combinatorial proof of Buchholz hydra termination is lacking.

\subsection{Our results}

In this paper we provide a simple, self-contained proof of termination of the Buchholz hydra game:

\begin{theorem}\label{thm_main}
    There exists no infinite battle in the Buchholz hydra game.
\end{theorem}

Our proof is very similar to Buchholz's second proof, except that our proof applies to any sequence of head choices by Hercules, and our exposition is clearer in these authors' opinion.

Independently of the proof of Theorem \ref{thm_main}, we provide a simple proof of the following:

\begin{lemma}\label{lem_o_to_b}
    If there exists no infinite battle under Okada's rule, then there exists no infinite battle under Buchholz's rule. Moreover, this fact can be proven in $\mathrm{RCA}_0$.
\end{lemma}

Thus, Okada's ordinal-diagram-based approach can be completed, to provide an alternative proof of hydra termination under Buchholz's original rule, for arbitrary head choices.

\section{Proof of Theorem \ref{thm_main}}\label{sec_main}

Call a hydra $H$ \emph{terminating} if there exists no infinite battle starting from $H$. Let $\mathcal H_0$ be the set of all hydras (meaning, all hydras in which roots are labeled $0$); and let $\mathcal T_0\subseteq \mathcal H_0$ be the set of all terminating hydras. Our goal is to prove that $\mathcal T_0 = \mathcal H_0$.

We now consider hydras in which roots can have arbitrary labels $a\le\omega$, not necessarily $0$. We call a hydra in which not all roots are labeled $0$ \emph{improper}.

For every $a\le\omega$, let $\mathcal H_a$ be the set of all hydras whose roots have labels smaller-equal to $a$. Hence, $\mathcal H_0 \subsetneq \mathcal H_1 \subsetneq \cdots \subsetneq \mathcal H_\omega$, where $\mathcal H_0$ are the hydras we are actually interested in.

In an improper hydra, not every head chopping has a defined outcome. Specifically, the outcome is undefined if the chopped head $u$ has a positive finite label, and no ancestor of $u$ has a smaller label. We call such a head $u$ an \emph{improper head}.

Let us define the outcome of chopping an improper head. We call such a move a \emph{special move}.

The individual trees of a hydra are called its \emph{components}. Call a hydra \emph{single-component} if it consists of a single tree.

A \emph{level-$n$ special move} is a special move applied to an improper head labeled $n$. Note that, for finite $n$, hydras in $\mathcal H_n$ only require special moves of levels $1,\ldots, n$, whereas hydras in $\mathcal H_\omega$ might require special moves of all finite levels.

We define by joint induction on $n$ the level-$n$ special moves, as well as the sets $\mathcal T_n \subseteq \mathcal H_n$ of hydras that terminate when considering level-$(\le n)$ special moves. The set $\mathcal T_0$ has already been defined, and does not require special moves.

Suppose by induction that $\mathcal T_{n-1}$ has already been defined. Then a level-$n$ special move consists of replacing an improper head labeled $n$ by an arbitrary single-component terminating hydra $H\in \mathcal T_{n-1}$. Hence, the root of $H$ has a label in $\{0,\ldots,n-1\}$. Note that, even though $H$ is terminating, the resulting hydra it is replaced into might or might not be terminating. After we have defined level-$n$ special moves, we define $\mathcal T_n\subseteq \mathcal H_n$ as the set of hydras with root labels up to $n$ that terminate when considering special moves of levels up to $n$.

Finally, we define $\mathcal T_\omega\subseteq\mathcal H_\omega$ as the set of hydras with arbitrary root labels which are terminating when considering special moves of all finite levels.

We will prove that, in fact, all hydras are terminating under special moves, so $\mathcal T_\omega=\mathcal H_\omega$. In particular, this will imply that $\mathcal T_a=\mathcal H_a$ for every $a\le\omega$, which includes our desired result $\mathcal T_0=\mathcal H_0$.

We start with a simple lemma, which is the main ingredient for extending Buchholz's proof to arbitrary head choices:

\begin{lemma}\label{lem_termin_components}
    Let $H=(h_1,\ldots,h_k)\in\mathcal H_\omega$ be a hydra. Then $H$ is terminating if and only if every component $h_i$ is terminating.
\end{lemma}

\begin{proof}
    For the first direction, if some $h_i$ has an infinite battle, then clearly $H$ has an infinite battle, in which all the other components of $H$ are ignored.

    For the other direction, suppose $H$ has an infinite battle. Color each initial component $h_i$ of $H$ with color $i$. Whenever the infinite battle makes a move in an $i$-colored component, replacing it with zero or more new components, color the new components with color $i$.

    Since only $k$ colors are used, the infinite battle must make infinitely many moves on components of some color $i$. Ignoring moves on components of other colors, we obtain an infinite battle starting at $h_i$.
\end{proof}

Given a hydra $H=(h_1,\ldots,h_k)$ and a label $a\le\omega$, we denote by $(H)_a$ the single-component hydra in which the root has label $a$ and has children $h_1, \ldots, h_k$.

We denote the already-dead, empty hydra by $\eps$.

\begin{lemma}\label{lem_add_root}
	Let $H=(h_1,\ldots,h_k)\in\mathcal T_\omega$, and let $a\le\omega$. Then $(H)_a\in \mathcal T_\omega$.
\end{lemma}

\begin{proof}
	Suppose for a contradiction that there exists a hydra $H$ and a label $a\le\omega$ such that $H$ is terminating but $(H)_a$ is not terminating. Then there must exist one such hydra $H$ that is \emph{minimal}, meaning one such that for all successors $H'$ of $H$ and all $b\le\omega$, the hydra $(H')_b$ is terminating.  (Otherwise, we would obtain an infinite battle sequence $H=H_1\to H_2\to H_3\to\cdots$ such that for each $i$, some $(H_i)_{b_i}$ is not terminating, contradicting the assumption that $H$ is terminating.)

    We will show that every move in $(H)_a$ takes us to a terminating hydra.
    
	If $k=0$ then $H=\eps$, so $(H)_a$ is just a root labeled $a$. If $a<\omega$ then the next move replaces the root by a terminating hydra, and if $a=\omega$ then the next move changes the root's label to a natural number, and the move after that replaces the root by a terminating hydra.
	
	Now suppose $k>0$, so $H$ is not empty. Note that $H$ and $(H)_a$ have the same heads. Consider chopping off a head $u$ of $h_i$ in $H$, resulting in the move $H\to H'$.
	
	If $u$ is a $0$-root, then $ H'=(h_1, \ldots, \cancel{h_i}, \ldots, h_k)$. When we chop off that head in $(H)_a$, we obtain $H''=((H')_a\,\ldots,(H')_a)$. By the minimality assumption, $(H')_a$ is terminating. Hence, by Lemma \ref{lem_termin_components}, so is $H''$.
	
	If $u$ is a $0$-non-root, or if $u$ is a proper head labeled $b>0$ (including $b=\omega$), or if $u$ is an improper head labeled $0<b\le a$, then the addition of the $a$ root does not alter the result. Meaning, in all these cases, the result of chopping $u$ in $(H)_a$ is $(H')_a$. Again, the latter hydra is terminating by the minimality assumption.
	
	Now suppose that $u$ is an improper head of $H$ labeled $b>a$. Hence, $u$ is a proper head in $(H)_a$. Let $h^*_i$ be the result of replacing $u$ by $(\eps)_0$ in $h_i$ (meaning, changing the label of $u$ to $0$). Since $(\eps)_0$ is terminating, this is a valid special move, so the hydra $H^*=(h_1,\ldots, h^*_i,\ldots,h_k)$ is a successor of $H$. By minimality of $H$, the hydra $(H^*)_{b-1}$ is terminating. Now let $h^{**}_i$ be the result of replacing $u$ by $(H^*)_{b-1}$ in $h_i$. Since $(H^*)_{b-1}$ is terminating, this is a valid special move, so the hydra $H^{**}=(h_1,\ldots,h_i^{**},\ldots,h_k)$ is a successor of $ H$. By minimality of $H$, the hydra $(H^{**})_a$ is terminating. But this is exactly the result of chopping off $u$ in $(H)_a$.
	
	Hence, every move in $(H)_a$ takes us to a terminating hydra. Hence, $(H)_a$ itself is terminating. Contradiction.
\end{proof}

Lemmas \ref{lem_termin_components} and \ref{lem_add_root} imply, by induction on the height of the hydra, that all hydras belong to $\mathcal T_\omega$. Theorem \ref{thm_main} is proven.

\section{Proof of Lemma \ref{lem_o_to_b}}\label{sec_o_to_b}

In this section we give a simple proof, independent of Theorem \ref{thm_main}, that, if every hydra battle terminates under Okada's rule, then every hydra battle terminates under Buchholz's rule. Hence, let us assume every hydra battle terminates under Okada's rule.

A subset $R$ of vertices of a hydra $H$ is called a \emph{trunk} of $H$ if $R$ is downwards closed, meaning for every vertex $v\in R$, all the ancestors of $v$, down to the root, are also contained in $R$.

\begin{lemma}\label{lem_trunk}
    Suppose hydra $H$ is terminating under Okada's rule, and let $R$ be a trunk of $H$. Then, there exists a battle sequence that transforms $H$ into $R$.
    (Moreover, this is true for all choices of replication parameters by the hydra.)
\end{lemma}
    
\begin{proof}
    Whenever Hercules makes a move outside of $R$, the hydra undergoes changes outside of $R$, perhaps copying a part of $R$ and putting it outside of $R$; however, $R$ itself remains unaffected. Hence, since $H$ is terminating, by Hercules playing outside of $R$ as long as $R$ is not the whole hydra, eventually the hydra will become $R$.
\end{proof}

\begin{lemma}\label{lem_lower_to_0}
    Suppose hydra $H$ is terminating under Okada's rule, and let $v$ be a head of $H$. Then there exists a battle sequence that lowers $l(v)$ to $0$, leaving $H$ otherwise unaffected.
\end{lemma}

\begin{proof}
    By (ordinal) induction on $l(v)$: An initial move on $v$ will lower the label of $v$ but might sprout branches on top of $v$. These branches can be eliminated by Lemma \ref{lem_trunk}, and then we can apply the induction assumption.
\end{proof}

\begin{figure}
    \centering
    \includegraphics[width=10cm]{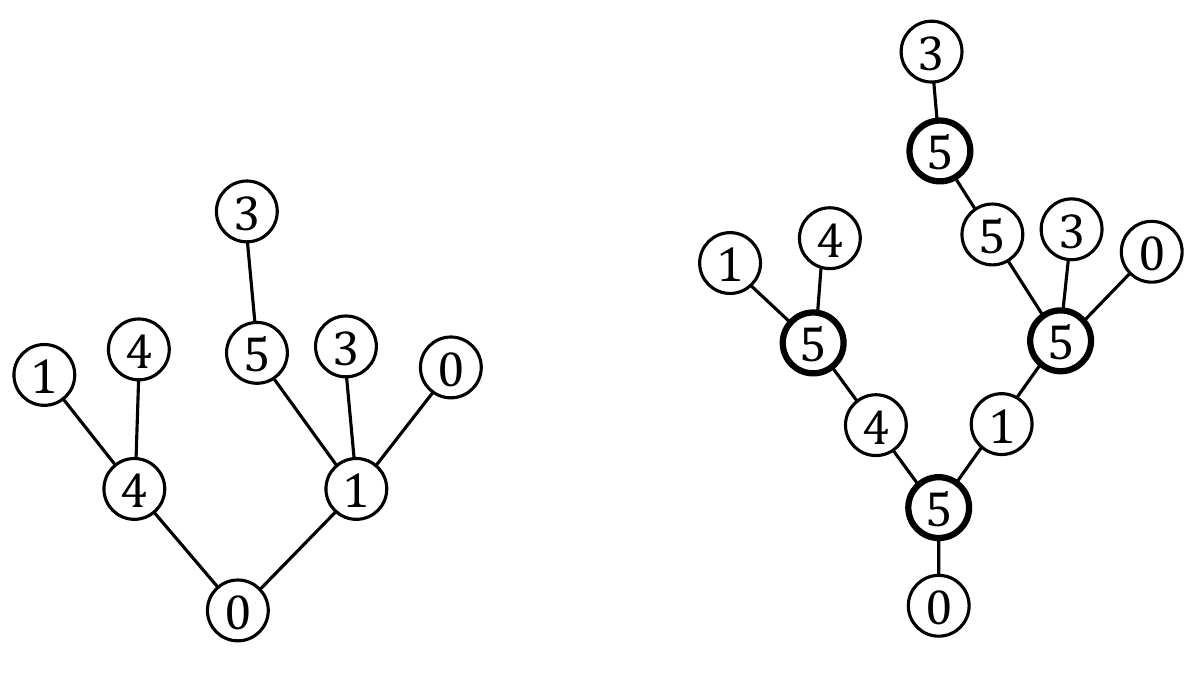}
    \caption{A hydra $H$ (left) and the corresponding hydra $\widehat H$ (right). Here $m=5$. The added $m$-vertices are bolded.}
    \label{fig_H-hat}
\end{figure}

(Compare Lemmas \ref{lem_trunk} and \ref{lem_lower_to_0} to \cite[Lemma 3]{HamanoOkada1998}.)

Let a hydra $H$ be given. Fix an upper bound $m\le \omega$ on the maximum label in $H$, and  $\widehat H$ be the hydra obtained from $H$ by replacing each non-head vertex $v$ by a vertex labeled $m$ whose parent is a vertex labeled $l(v)$. See Figure \ref{fig_H-hat}. We show that every battle on $H$ under Buchholz's rule can be simulated by a battle on $\widehat H$ under Okada's rule.

\begin{observation}\label{obs_sim_nonzero}
    Suppose Hercules chops off a head $u$ of $H$ with $0<l(u)\le \omega$, obtaining $H'$ under Buchholz's rule. Then chopping off the corresponding head in $\widehat H$ will produce $\widehat H'$ under Okada's rule.
\end{observation}

\begin{lemma}\label{lem_sim_zero}
    Suppose Hercules chops off a head $u$ of $H$ with $l(u)=0$, obtaining $H'$. Then there exists a sequence of moves that transforms $\widehat H$ into $\widehat H'$ under Okada's rule.
\end{lemma}

\begin{proof}
    If $u$ is a root of $H$ then we are trivially done. Otherwise, let $v$ be the parent of $u$. $H'$ contains $n_k$ new copies of the subtree rooted at $v$, where $n_k$ is the replication parameter.

    In $\widehat H$, there is a node $w$ labeled $m$ between $u$ and $v$. Chopping off $u$ with positive replication parameter produces some number of new copies of the subtree rooted at $w$. By Lemmas \ref{lem_trunk} and \ref{lem_lower_to_0}, all the new copies of $w$ can be eliminated except for one copy $w'$, in which $w'$ is a head, and its label is zero. By chopping off $w'$ with replication parameter $n_k$, we obtain the desired copies of the subtree rooted at $v$. If $u$ was the only child of $v$ in $H$, then in $H'$ the new copies of $v$ are heads. Hence, in the $\widehat H$-battle we need to remove the $m$-nodes on top of them. But again this can be easily accomplished with Lemma \ref{lem_trunk}. We obtain $\widehat H'$, as desired.
\end{proof}

Hence, if $H$ had an infinite battle under Buchholz's rule, then $\widehat H$ would have an infinite battle under Okada's rule. This contradiction completes the proof.

The above argument can be carried out in $\mathrm{RCA}_0$: A coding of labeled hydras and their legal moves can be done with primitive recursion. The construction of $\widehat H$ from $H$ can be carried out with primitive recursion as well. Thus, Lemma \ref{lem_trunk} can be proven using recursive comprehension. Lemma \ref{lem_lower_to_0} can be proven using $\Sigma_1^0$-induction. The concatenating of the $\widehat H$-battles simulating the $H$-battle can be carried out using recursive comprehension and $\Sigma_1^0$-induction as well. Lemma \ref{lem_o_to_b} is proven.

\paragraph{Acknowledgments.} The first author would like to thank Andreas Weiermann and Fedor Pakhomov for hospitality at Ghent University in 2023, and especially to Fedor for explaining to him the main ideas of Section 1 of \cite{B} during that visit.

\paragraph{AI disclosure.} We relied on ChatGPT to compare our proof in Section \ref{sec_main} to Buchholz's second proof, as well as for the provability of Lemma \ref{lem_o_to_b} in $\mathrm{RCA}_0$. We also relied on ChatGPT for literature search and comparison; in particular, it identified the gap in Okada's proof. ChatGPT also assisted with editing the manuscript. 

\bibliographystyle{plainurl}
\bibliography{Buchholz_hydras}

\end{document}